\documentclass[11pt,a4paper]{article}
\usepackage[T1]{fontenc}
\usepackage{lmodern,amsmath,amssymb,amsthm,mathtools}
\usepackage[margin=29mm]{geometry}
\usepackage{microtype}
\usepackage{graphicx}
\usepackage{tikz}
\usetikzlibrary{automata,positioning,arrows.meta}
\usepackage{booktabs}
\usepackage{hyperref}
\hypersetup{colorlinks=true,linkcolor=blue,citecolor=blue,urlcolor=blue}
\newtheorem{theorem}{Theorem}[section]
\newtheorem{proposition}[theorem]{Proposition}
\newtheorem{corollary}[theorem]{Corollary}

\theoremstyle{remark}\newtheorem{remark}[theorem]{Remark}
\newtheorem{problem}[theorem]{Problem}
\newcommand{\F}{\mathbb F}
\newcommand{\Z}{\mathbb Z}
\newcommand{\Q}{\mathbb Q}
\newcommand{\R}{\mathbb R}
\newcommand{\cS}{\mathcal S}

\title{Pseudorandomness of algebraic binary sequences}
\author{Arne Winterhof\\\small Johann Radon Institute for Computational and Applied Mathematics\\[-1mm]\small Austrian Academy of Sciences, Linz, Austria}
\date{}
\begin{document}
\maketitle
\begin{abstract}
We survey pseudorandomness properties of binary sequences whose generating series is algebraic in one of three different senses: over the rational function field $\F_2(x)$, as a $2$-adic integer over $\Q$, or as a real number over $\Q$. The first class consists precisely of the $2$-automatic sequences. Algebraicity yields lower bounds for the $N$th linear complexity in the first setting and for the $N$th $2$-adic complexity in the second. In the real setting, Diophantine approximation gives analogous restrictions on rational approximations. We illustrate both desirable and undesirable features of these constructions by the Thue--Morse sequence, its subsequence along squares, and binary expansions of algebraic $2$-adic integers and real algebraic numbers. We place the three complexity measures in a common framework of rational approximation, compare elementary Liouville-type bounds with Roth-type results and continued fractions, and discuss normality, subword complexity, the intersections of the three classes, and several open problems.
\end{abstract}

\section{Introduction}
A pseudorandom binary sequence is generated deterministically but is expected to imitate certain properties of a random sequence. Which properties matter depends on the application. In particular, large linear complexity is important for resistance to attacks based on linear recurrences, while balance, low correlation, and sufficiently rich collections of short patterns are desirable for other purposes. No single measure captures all aspects of pseudorandomness; see, for example, \cite{MWsurvey,WinterhofSurvey}.

In this paper we focus on an algebraic approach. To a binary sequence $\cS=(s_n)_{n\geq0}$ we associate three objects,
\begin{equation}\label{eq:three}
 G_{\cS}(x)=\sum_{n\geq0}s_nx^n\in\F_2[[x]],\qquad
 \alpha_{\cS}=\sum_{n\geq0}s_n2^n\in\Z_2,\qquad
 \xi_{\cS}=\sum_{n\geq0}s_n2^{-n-1}\in[0,1].
\end{equation}
The coefficients in the first expression are interpreted in $\F_2$ and in the other two in $\Z$. The series converge in the $x$-adic, $2$-adic, and ordinary real topologies, respectively. We investigate the cases where $G_{\cS}(x)$ is algebraic over $\F_2(x)$, $\alpha_{\cS}$ is algebraic over $\Q$, or $\xi_{\cS}$ is algebraic over $\Q$. We call the corresponding sequences \emph{automatic}, \emph{$2$-adic algebraic}, and \emph{real algebraic}, respectively.

\begin{figure}[htbp]
\centering
\begin{minipage}{0.45\textwidth}\centering
\includegraphics[width=0.88\linewidth]{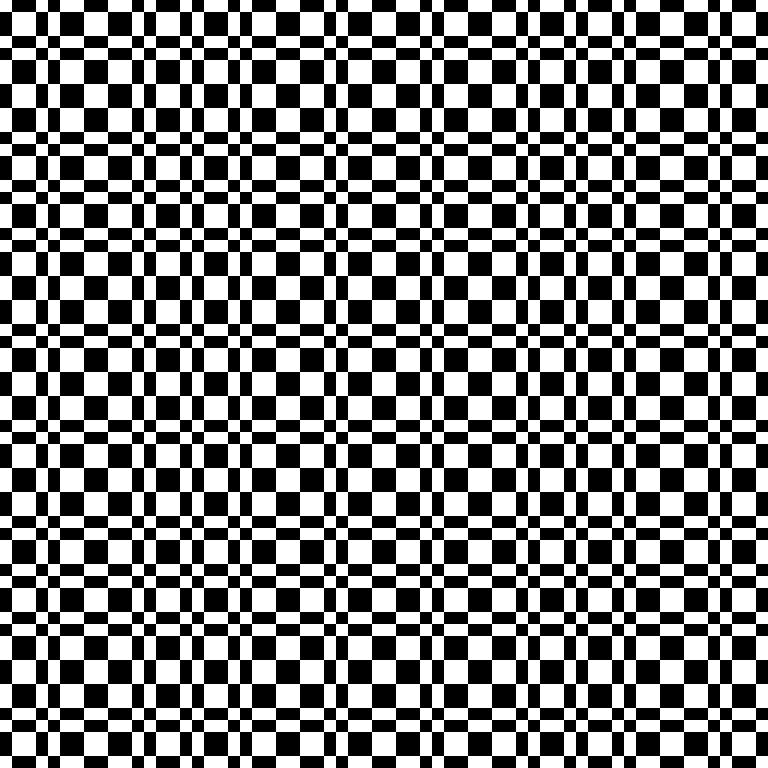}\\
(a) Thue--Morse sequence
\end{minipage}\hfill
\begin{minipage}{0.45\textwidth}\centering
\includegraphics[width=0.88\linewidth]{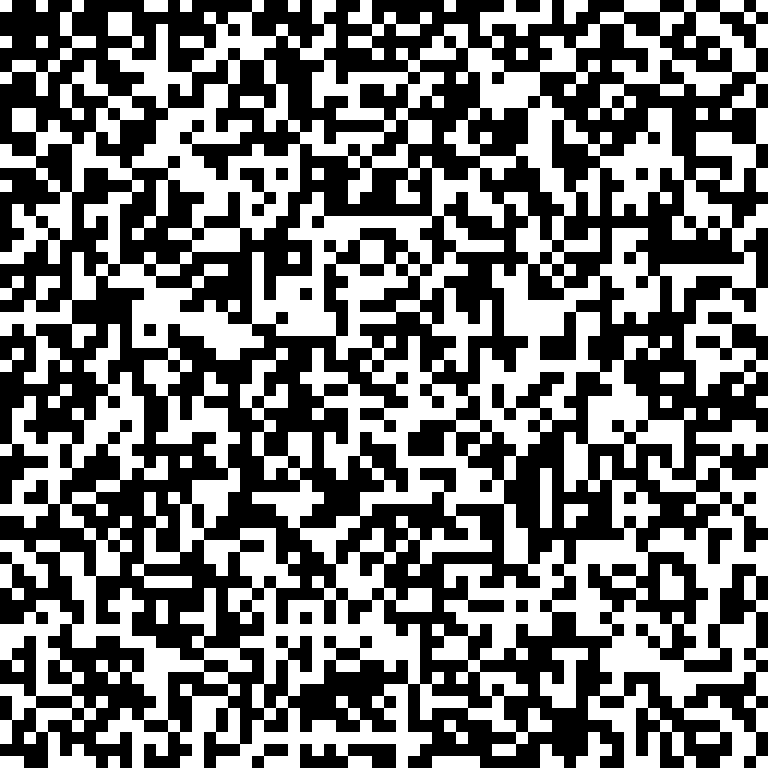}\\
(b) Thue--Morse sequence along squares
\end{minipage}
\caption{The first $4096$ elements of the Thue--Morse sequence $t_n$ and of its subsequence $t_{n^2}$, arranged in $64$ rows of $64$ elements. Zeros are white and ones are black, as in the SETA 2026 lecture.}
\label{fig:thue}
\end{figure}

These classes have rather different pseudorandomness properties. Their algebraicity constrains rational approximation in the relevant metric. This simple unifying principle explains why automatic sequences have large linear complexity and $2$-adic algebraic sequences have large $2$-adic complexity. For real algebraic sequences, Roth's theorem provides an asymptotic analogue. At the same time, algebraicity has strong consequences for the occurrence of finite words. The resulting contrasts form the main theme of this survey. Figure~\ref{fig:thue} illustrates how sampling an automatic sequence along squares can visually obscure its regular structure.

\section{Three completions and rational approximation}
A finite binary prefix can be interpreted as a truncated formal series, a residue class modulo $2^N$, or an initial segment of a real binary expansion. The corresponding rational approximation problems are similar but not identical. In the formal series setting, the relevant height is a polynomial degree; in the $2$-adic setting we use the maximum of the ordinary sizes of numerator and denominator; in the real setting we use the denominator. In particular, an inequality for one complexity measure need not imply an inequality for either of the other two.

For a rational function $g/f\in\F_2(x)$, normalized by $f(0)=1$, define its degree height by $\max\{\deg f,1+\deg g\}$. For $a/q\in\Q$ with $q$ odd, the arithmetic height used below is $\max\{|a|,q\}$. In the real setting we approximate $\xi\in[0,1]$ by fractions $a/q$ with $0\leq a\leq q$, and the denominator $q$ alone measures the cost. The precise definitions of the resulting finite-prefix complexities appear in the next section.

The elementary algebraic argument common to the three settings is worth recording. If an algebraic element $\alpha$ of degree $d$ is a root of a polynomial $h$, then an approximation $a/q$ produces the nonzero integer $q^d h(a/q)$ (or the analogous polynomial in $x$). Its nonvanishing and a bound for its size restrict the accuracy of approximation. This is the basic mechanism behind Liouville's inequality. Improvements to the exponent depend on the absolute value and on the characteristic of the underlying field.

\section{Measures of pseudorandomness}
\subsection{Linear and $2$-adic complexity}
The $N$th linear complexity $L(\cS,N)$ is the least nonnegative integer $L$ for which there exist $c_0,\ldots,c_{L-1}\in\F_2$ such that
\begin{equation}\label{eq:linrec}
 s_{n+L}=\sum_{j=0}^{L-1}c_js_{n+j}\quad(0\leq n\leq N-L-1).
\end{equation}
As usual, the empty recurrence is allowed when the observed prefix is zero. For a uniformly random binary sequence, the expected $N$th linear complexity is $N/2+O(1)$; see \cite{Gustavson,Niederreiter}. Deviations of logarithmic order occur infinitely often almost surely, unlike the exceptionally regular linear complexity profile of some automatic sequences.

There is a convenient rational-approximation interpretation. Let $G=G_{\cS}$. Then $L(\cS,N)$ is the least $L$ such that
\begin{equation}\label{eq:pade}
 f(x)G(x)\equiv g(x)\pmod{x^N},\qquad
 f(0)=1,\quad \deg f\leq L,\quad\deg g<L.
\end{equation}
Indeed, reversing the coefficients of the recurrence polynomial in \eqref{eq:linrec} gives $f$, and conversely. Thus $G$ is approximated by $g/f$ to $x$-adic accuracy $2^{-N}$, where $|x^ku(x)|_x=2^{-k}$ if $u(0)\ne0$.

The $N$th $2$-adic complexity is defined by
\begin{equation}\label{eq:adic}
 \lambda(\cS,N)=\log_2\min\left\{\max\{|a|,q\}:a\in\Z,\ q\geq1\text{ odd},\quad
 q\sum_{n=0}^{N-1}s_n2^n\equiv a\pmod{2^N}\right\}.
\end{equation}
It measures the size of a rational approximation $a/q$ to $\alpha_{\cS}$ in $\Q_2$, and is closely connected with feedback-with-carry shift registers. Unlike $L(\cS,N)$, the quantity $\lambda(\cS,N)$ need not be an integer. The condition in \eqref{eq:adic} is equivalent to
\begin{equation}\label{eq:adicapprox}
 \left|\alpha_{\cS}-\frac aq\right|_2\leq2^{-N},
\end{equation}
since $q$ is odd. Chen and Winterhof \cite{CWprob} proved that the expectation for random binary sequences satisfies
\begin{equation}\label{eq:mean}
 \mathbb E\lambda(\cS,N)=\frac N2+O(\log N),
\end{equation}
and established an almost-sure $N/2+O(\log N)$ law for the $N$th $2$-adic complexity.

\subsection{Rational complexity in the real setting}
For the real number $\xi_{\cS}$ in \eqref{eq:three}, we put
\begin{equation}\label{eq:rationaldef}
\rho(\cS,N)=\log_2\min\left\{q\geq1:\ \exists a\in\Z,\ 0\leq a\leq q,\quad
\left|\xi_{\cS}-\frac aq\right|\leq2^{-N}\right\}.
\end{equation}
This is an approximation complexity of the \emph{whole} real number $\xi_{\cS}$ at precision $2^{-N}$, rather than a statistic determined solely by its first $N$ digits. This distinction is particularly important when comparing numerical experiments with linear and $2$-adic complexity, which are determined by a prefix. The quantities in \eqref{eq:rationaldef} are closely connected with continued-fraction convergents and intermediate convergents of $\xi_{\cS}$.

For a uniformly random binary sequence, the corresponding real number
$\xi_{\cS}$ is uniformly distributed on $[0,1]$. The metric theory of
continued fractions gives a third random benchmark.
\begin{proposition}\label{prop:randomrational}
For independent, uniformly distributed binary digits, one has
\[
 \rho(\cS,N)=\frac N2+o(N)\quad\text{almost surely},
 \qquad
 \mathbb E\rho(\cS,N)=\frac N2+o(N).
\]
\end{proposition}
\begin{proof}
Almost every real number has irrationality exponent two
\cite{BugeaudBook}. For such a number, for every $\varepsilon>0$ all
sufficiently large reduced rational approximations satisfy
$|\xi-a/q|\ge q^{-2-\varepsilon}$. Hence
$\liminf_{N\to\infty}\rho(\cS,N)/N\ge1/2$.
If $p_j/q_j$ are its continued-fraction convergents, the same
irrationality-exponent property implies
$q_{j+1}\le q_j^{1+\varepsilon}$ for all sufficiently large $j$.
Choosing the first $q_j\ge2^{N/2}$ and using
$|\xi-p_j/q_j|<q_j^{-2}\le2^{-N}$ yields
$\limsup_{N\to\infty}\rho(\cS,N)/N\le1/2$.
Finally, truncating the binary expansion of $\xi$ after $N$ digits
produces a fraction with denominator $2^N$ and error at most $2^{-N}$.
Thus $0\le\rho(\cS,N)/N\le1$, and bounded convergence gives the
assertion about expectations.
\end{proof}
The $o(N)$ estimate is sufficient for the comparison here; it should
not be confused with the sharper error terms known for the other two
complexity measures. More refined metric results on continued fractions
include Khintchine's theorem and L\'evy's theorem on the growth of
convergent denominators \cite{BugeaudBook}.

\subsection{Other measures}
For a finite binary prefix, balance is measured by $\left|\sum_{n<N}(-1)^{s_n}\right|$. The correlation measure of order $k$ involves maxima of sums
\begin{equation}\label{eq:corr}
 \left|\sum_{n=0}^{M-1}(-1)^{s_{n+d_1}+\cdots+s_{n+d_k}}\right|,
\end{equation}
over admissible distinct shifts $d_1<\cdots<d_k$ and lengths $M$ within the prefix. The well-distribution measure similarly controls signed sums along arithmetic progressions. Precise conventions and typical random values are discussed in \cite{MWsurvey,WinterhofSurvey}.

The maximum-order complexity measures the shortest nonlinear feedback rule reproducing the observed prefix. For the original Thue--Morse and Rudin--Shapiro sequences, Sun and Winterhof proved explicit formulas showing that this complexity can have order $N$, despite bounded expansion complexity \cite{SunWinterhofOriginal}. The expansion complexity measures the minimal total degree of a nonzero polynomial $h(x,y)\in\F_2[x,y]$ for which $h(x,G(x))\equiv0\pmod{x^N}$. If $G$ is algebraic over $\F_2(x)$, its expansion complexity is bounded independently of $N$.

Finally, let $p(\cS,k)$ be the number of distinct blocks of length $k$ occurring in $\cS$. Clearly $1\leq p(\cS,k)\leq2^k$. A sequence is \emph{normal} if each binary word of length $k$ has limiting frequency $2^{-k}$, for every fixed $k$. Normality implies $p(\cS,k)=2^k$ for every $k$, but the converse need not hold.

\section{Automatic sequences and linear complexity}
\subsection{Christol's theorem and a general bound}
Roughly speaking, an automatic sequence is generated by a finite machine which reads the digits of an integer $n$ in a fixed base and then outputs the $n$th sequence element. The machine has only finitely many states, and each input digit determines the next state. Thus an automatic sequence may be generated without storing the preceding sequence elements, but the finite number of states imposes a strong structure.

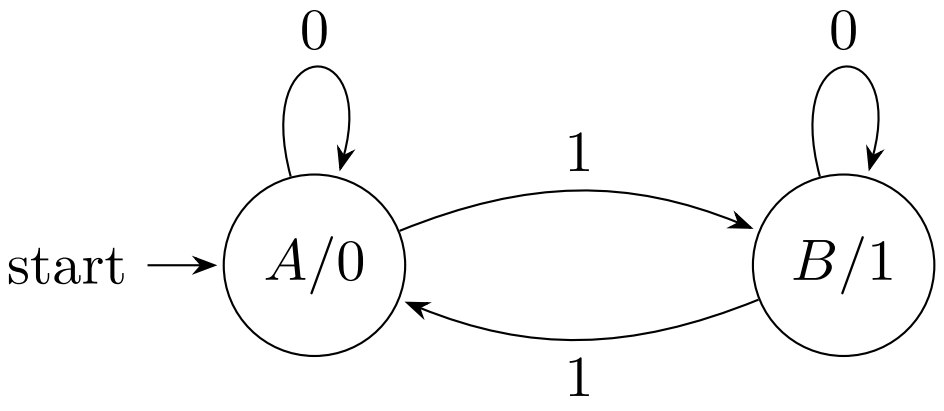
\begin{figure}[htbp]
\centering
\begin{tikzpicture}[>=Stealth,shorten >=1pt,node distance=3.5cm,on grid,auto,
 every state/.style={draw,circle,minimum size=12mm}]
 \node[state,initial,initial text={start}] (A) {$A/0$};
 \node[state,right=of A] (B) {$B/1$};
 \path[->] (A) edge[loop above] node {$0$} (A)
                 edge[bend left=22] node {$1$} (B)
           (B) edge[loop above] node {$0$} (B)
                 edge[bend left=22] node {$1$} (A);
\end{tikzpicture}
\caption{The Thue--Morse automaton. The labels $A/0$ and $B/1$ indicate states and their output symbols.}
\label{fig:automaton}
\end{figure}

The Thue--Morse sequence provides the simplest example. Consider the two-state automaton in Figure~\ref{fig:automaton}. Starting in state $A$, we read the binary expansion of $n$ from left to right. Reading a $0$ leaves the state unchanged, whereas reading a $1$ switches between $A$ and $B$. The output is $0$ in state $A$ and $1$ in state $B$. Hence the output is the parity of the number of ones in the binary expansion of $n$, exactly the Thue--Morse element $t_n$. For instance, $n=5=(101)_2$ leads from $A$ to $B$, then stays at $B$, and finally returns to $A$, giving $t_5=0$.

A remarkable fact is that this simple finite-state description is equivalent to an algebraic property of the generating series. The following characterization is fundamental.
\begin{theorem}[Christol; see \cite{Christol,AlloucheShallit}]\label{thm:christol}
A binary sequence $\cS$ is $2$-automatic if and only if $G_{\cS}(x)$ is algebraic over $\F_2(x)$.
\end{theorem}
Automatic sequences are therefore natural test cases for the interaction between algebraicity and pseudorandomness. Their subword complexity satisfies $p(\cS,k)=O(k)$; in particular, they cannot be normal. On the other hand, algebraicity enforces substantial linear complexity when the sequence is not ultimately periodic.

\begin{theorem}[M\'erai--Winterhof \cite{MWlinear}]\label{thm:linear}
Let $\cS$ be a binary sequence and let
\[
 h(x,y)=\sum_{i=0}^d h_i(x)y^i\in\F_2[x,y]\setminus\{0\},\qquad h(x,G_{\cS}(x))=0,
\]
where $h(x,y)$ has no root in $\F_2(x)$. Put $M=\max_{0\leq i\leq d}(\deg h_i-i)$, with $\deg0=-\infty$. Then
\begin{equation}\label{eq:mw}
 \frac{N-M}{d}\leq L(\cS,N)\leq\frac{(d-1)N+M+1}{d}.
\end{equation}
\end{theorem}
The hypothesis about rational roots excludes the ultimately periodic case. In particular, every non-ultimately-periodic automatic binary sequence has $L(\cS,N)\gg N$, where the implied constant may depend on the sequence.

Here is the essential argument behind the lower bound. Suppose \eqref{eq:pade} holds and write $G=G_{\cS}$. Then
\[
 f(x)^dh(x,g(x)/f(x))=\sum_{i=0}^d h_i(x)g(x)^if(x)^{d-i}
\]
is divisible by $x^N$. It is nonzero because $g/f$ is not a rational root of $h$. Its degree is at most $dL+M$, using $\deg g<L$ and $\deg f\leq L$. Consequently $N\leq dL+M$. This is a formal-power-series counterpart of Liouville's elementary inequality for algebraic numbers. The upper bound follows from the complementary approximation argument in \cite{MWlinear}.

\subsection{The Thue--Morse sequence}
The Thue--Morse sequence $\mathcal T=(t_n)_{n\geq0}$ is defined by
\begin{equation}\label{eq:tm}
 t_0=0,\qquad t_{2n}=t_n,\qquad t_{2n+1}=1-t_n\quad(n\geq0).
\end{equation}
Equivalently, $t_n$ is the parity of the sum of the binary digits of $n$. Its initial terms are
\[
 0110100110010110\cdots.
\]
The recursion immediately gives an algebraic equation for its generating series $T(x)=\sum_{n\geq0}t_nx^n$ over $\F_2$:
\begin{align*}
 T(x)&=T(x)^2+x\left(T(x)^2+\frac1{1+x^2}\right),\\
 (1+x)^3T(x)^2+(1+x)^2T(x)+x&=0.
\end{align*}
Thus $T(x)$ is algebraic of degree two. It is not rational, since the Thue--Morse sequence is not ultimately periodic. Its minimal polynomial over $\F_2(x)$ is
\begin{equation}\label{eq:tmminimal}
 y^2+\frac{y}{1+x}+\frac{x}{(1+x)^3}.
\end{equation}
In particular, its expansion complexity remains bounded, although its linear complexity is large.

\begin{theorem}[M\'erai--Winterhof \cite{MWlinear}]
For $N\geq1$, the Thue--Morse sequence satisfies
\begin{equation}\label{eq:tmlinear}
 L(\mathcal T,N)=2\left\lfloor\frac{N+2}{4}\right\rfloor.
\end{equation}
\end{theorem}
Hence $L(\mathcal T,N)=N/2+O(1)$, a particularly regular profile. For illustration, the lower bound $L(\mathcal T,N)\geq(N-1)/2$ can also be seen directly from \eqref{eq:tmminimal}. If $fT\equiv g\pmod{x^N}$ with $\deg f\leq L$ and $\deg g<L$, then
\[
 (1+x)^3g^2+(1+x)^2fg+xf^2
\]
is a nonzero polynomial divisible by $x^N$ and of degree at most $2L+1$. Thus $N\leq2L+1$.

The sequence is balanced and has good well-distribution properties, but it has very large correlation measure of order two. Moreover, neither $000$ nor $111$ occurs as a factor. These facts emphasize that good linear complexity does not imply randomness in other senses. In fact, its linear subword complexity is dramatically smaller than the $2^k$ words available at length $k$.

\subsection{Subsequences of automatic sequences}
One way to reduce the visible automatic structure is to sample an automatic sequence at sparse indices. Typical choices are squares, higher powers, polynomial values, primes, Piatetski--Shapiro indices $\lfloor n^c\rfloor$ with $1<c<2$, and geometric progressions. A survey of known pseudorandomness results for such subsequences is given in \cite{MWsurvey}.

Consider $\mathcal U=(u_n)_{n\geq0}$ with $u_n=t_{n^2}$. This sequence is not automatic. It is normal, so every fixed binary word occurs with the expected limiting frequency, in striking contrast to $\mathcal T$ itself. Its expansion complexity is unbounded, and it retains strong lower bounds for complexity measures. The following result is particularly relevant here.
\begin{theorem}[Sun--Winterhof \cite{SunWinterhof}]
For the Thue--Morse sequence along squares,
\[
 L(\mathcal U,N)\gg N^{1/2}.
\]
\end{theorem}
The lower bound is obtained through maximum-order complexity, which is bounded above by linear complexity. Popoli \cite{Popoli} subsequently extended the maximum-order-complexity results of Sun and Winterhof from square indices to polynomial subsequences of the Thue--Morse and Rudin--Shapiro sequences. Thus the phenomenon is not restricted to the special choice $n^2$; the generalization also answers an open problem posed in the earlier work.\par
This lower bound is far from the random benchmark $N/2$. Numerical data suggest a much stronger asymptotic relation.
\begin{problem}\label{prob:squares}
Prove or disprove that
\[
 L((t_{n^2})_{n\geq0},N)=\frac N2+o(N).
\]
\end{problem}
Normality alone does not imply such a linear-complexity asymptotic. It concerns the frequencies of fixed words, whereas linear complexity can be governed by recurrences involving lengths increasing with $N$. The transition from $\mathcal T$ to $(t_{n^2})$ therefore provides a useful warning against treating different pseudorandomness measures as interchangeable.

\section{Algebraic $2$-adic integers and $2$-adic complexity}
\subsection{An algebraic lower bound}
The binary expansion of each $\alpha\in\Z_2$ is unique. When $\alpha=\alpha_{\cS}$ is algebraic over $\Q$, a polynomial equation controls rational approximations to its binary digits.
\begin{theorem}[Chen--Winterhof \cite{CWalgebraic}]\label{thm:adic}
Suppose $\alpha_{\cS}$ is a root of
\[
 h(Y)=\sum_{i=0}^d h_iY^i\in\Z[Y],\qquad d\geq2,
\]
where $h$ has no rational root. Put $H=\sum_{i=0}^d|h_i|$. Then for every $N\geq1$,
\begin{equation}\label{eq:adicbound}
 \frac{N-\log_2 H}{d}\leq\lambda(\cS,N)
 \leq\frac{d-1}{d}N+\frac{\log_2 H}{d}+1.3.
\end{equation}
\end{theorem}
In particular, a fixed algebraic degree $d$ yields $\lambda(\cS,N)\gg N$. The lower bound has a short proof, parallel to that of Theorem~\ref{thm:linear}.
\begin{proof}[Proof of the lower bound]
Let $q>0$ be odd and $a\in\Z$ with $q\alpha_{\cS}\equiv a\pmod{2^N}$. Since $h(\alpha_{\cS})=0$,
\[
 B=\sum_{i=0}^d h_i a^iq^{d-i}\equiv0\pmod{2^N}.
\]
As $h$ has no rational root, $B=q^dh(a/q)\ne0$. Therefore
\[
 2^N\leq|B|\leq H\max\{|a|,q\}^d.
\]
Taking binary logarithms and minimizing over the admissible pairs $(a,q)$ proves the assertion.
\end{proof}
The upper bound in \eqref{eq:adicbound} is more delicate; see \cite{CWalgebraic}. For degree two, the bounds place $\lambda(\cS,N)$ within a bounded distance of $N/2$. This is the strongest possible order of magnitude in view of the random benchmark \eqref{eq:mean}.

\subsection{An explicit quadratic example}
The equation $Y^2+7=0$ has two solutions in $\Z_2$. Choosing the solution $\alpha\equiv1\pmod4$ gives a binary sequence beginning
\begin{equation}\label{eq:sqrt}
 \alpha=\sqrt{-7}=1+2^2+2^4+2^5+2^7+\cdots.
\end{equation}
The other solution is $-\alpha$. These expansions are obtained recursively from the congruences $\alpha^2\equiv-7\pmod{2^m}$. For example, the initial digits in \eqref{eq:sqrt} follow by lifting solutions modulo increasing powers of two. Theorem~\ref{thm:adic} with $h(Y)=Y^2+7$ and $H=8$ gives
\begin{equation}\label{eq:sqrtbound}
 \lambda(\cS,N)\geq\frac{N-3}{2}.
\end{equation}
Thus the $2$-adic complexity is close to the random benchmark. The linear complexity of this same binary sequence is much less understood. The numerical evidence discussed in \cite{CWalgebraic} suggests that it, too, may be close to $N/2$.
\begin{problem}\label{prob:adiclinear}
Does every binary sequence associated with an algebraic $2$-adic integer of degree two satisfy
\[
 L(\cS,N)=\frac N2+o(N)?
\]
\end{problem}
The problem is intentionally stronger than merely proving $L(\cS,N)\gg N$. There is no known analogue of Christol's theorem that would automatically supply linear complexity estimates from algebraicity over $\Q_2$.

\subsection{Automatic sequences viewed $2$-adically}
The $2$-adic complexity of the Thue--Morse sequence is an especially interesting test. The formal series $T(x)$ is algebraic over $\F_2(x)$, but the corresponding $2$-adic integer $\sum t_n2^n$ is transcendental over $\Q$; see Section~\ref{sec:intersections}. Thus Theorem~\ref{thm:adic} cannot be applied to it.
\begin{theorem}[Chen--Chen--Obrovsky--Winterhof \cite{CCOW}]
The Thue--Morse sequence satisfies
\[
 \lambda(\mathcal T,N)\geq\frac N5.
\]
\end{theorem}
This is a nontrivial linear lower bound despite the strong automatic structure. Computations suggest a substantially more precise estimate.
\begin{problem}\label{prob:tmadic}
Prove or disprove
\[
 \lambda(\mathcal T,N)=\frac N2+O(\log N).
\]
\end{problem}
The interaction of maximum-order complexity and $2$-adic complexity, including bounds applicable to specific automatic sequences, is developed in \cite{CCOW}.

\section{Real algebraic binary expansions}
\subsection{Liouville's inequality and Roth's theorem}
Let $\xi=\xi_{\cS}\in(0,1)$ be irrational and algebraic of degree $d\geq2$. Liouville's inequality implies the existence of an effective constant $c(\xi)>0$ such that
\begin{equation}\label{eq:liouvillereal}
\left|\xi-\frac aq\right|\geq c(\xi)q^{-d}
\qquad (q\geq1,\ a\in\Z).
\end{equation}
Consequently, $\rho(\cS,N)\geq N/d-O_{\xi}(1)$. Roth's theorem \cite{Roth} gives a much stronger asymptotic statement: for every $\varepsilon>0$,
\begin{equation}\label{eq:roth}
\left|\xi-\frac aq\right|<q^{-2-\varepsilon}
\end{equation}
has only finitely many reduced rational solutions $a/q$. It follows that
\begin{equation}\label{eq:realbound}
\rho(\cS,N)\geq\frac{N}{2+\varepsilon}-O_{\xi,\varepsilon}(1),
\qquad N\longrightarrow\infty.
\end{equation}
The constant in Roth's theorem is in general ineffective. For this reason the finite-$N$ and asymptotic statements should be distinguished.

In fact, the matching upper bound in the real algebraic case follows from continued fractions and Roth's theorem. We give the argument, since it illustrates how the classical theory translates into a complexity statement.
\begin{theorem}\label{thm:realhalf}
If $\xi_{\cS}$ is irrational and algebraic over $\Q$, then
\[
\rho(\cS,N)=\frac N2+o(N).
\]
\end{theorem}
\begin{proof}
Write $p_j/q_j$ for the convergents of the regular continued fraction of $\xi=\xi_{\cS}$. Recall that
\[
\left|\xi-\frac{p_j}{q_j}\right|<\frac{1}{q_jq_{j+1}}<\frac1{q_j^2},
\]
and that the denominators $q_j$ increase. For each $N$, choose the first $j$ for which $q_j\geq2^{N/2}$. The preceding convergent has denominator less than $2^{N/2}$, while $p_j/q_j$ approximates $\xi$ within $2^{-N}$. By Roth's theorem, for every $\varepsilon>0$ and all sufficiently large $j$,
\[
q_{j+1}\leq q_j^{1+\varepsilon}.
\]
Indeed, otherwise the preceding convergent would yield infinitely many approximations better than $q_j^{-2-\varepsilon}$, after a harmless adjustment of $\varepsilon$. Thus $\log_2 q_j\leq(1+\varepsilon)N/2$ for large $N$, and $\limsup\rho(\cS,N)/N\leq1/2$. The reverse inequality follows from \eqref{eq:realbound}.
\end{proof}

\begin{remark}
The upper estimate $\rho(\cS,N)\leq N/2+O(1)$ is \emph{not} an unconditional consequence of Dirichlet's theorem for the particular definition \eqref{eq:rationaldef}. Large partial quotients can cause jumps in the smallest admissible denominator. The $o(N)$ conclusion above uses the algebraicity assumption through Roth's theorem. For almost all real numbers, metric continued-fraction results provide related estimates.
\end{remark}

\subsection{A $2$-adic Roth theorem}
Roth's theorem has a $p$-adic analogue, which yields a complementary result to the effective algebraic bound \eqref{eq:adicbound}. Let $\alpha\in\Z_2$ be algebraic and irrational. For any $\varepsilon>0$, the inequality
\begin{equation}\label{eq:padicroth}
\left|\alpha-\frac aq\right|_2<\max\{|a|,q\}^{-2-\varepsilon}
\end{equation}
has only finitely many reduced rational solutions $a/q$ with $q$ odd (as a consequence of the $p$-adic form of Roth's theorem \cite{PadicRoth}). Reducing an admissible pair $(a,q)$ in \eqref{eq:adic} cannot increase its height, and the denominator remains odd. Hence
\begin{equation}\label{eq:padicrholower}
\lambda(\cS,N)\geq\frac{N}{2+\varepsilon}-O_{\alpha,\varepsilon}(1)
\end{equation}
for sufficiently large $N$, and in particular
\[
\liminf_{N\to\infty}\frac{\lambda(\cS,N)}N\geq\frac12.
\]
The difference from \eqref{eq:adicbound} is that the latter gives explicit inequalities for \emph{every} $N$ in terms of the coefficients of a defining polynomial, whereas the Roth-type statement is asymptotic and ineffective. For degree two, \eqref{eq:adicbound} already gives $\lambda(\cS,N)=N/2+O(1)$.

\subsection{Continued fractions in characteristic two}
There is also a continued-fraction theory for Laurent series over $\F_2$, with partial quotients in $\F_2[x]$. It describes best rational approximations to $G_{\cS}(x)$ and hence the jumps in the linear complexity profile. The Berlekamp--Massey algorithm is another way to compute these approximations from finite prefixes. In contrast to the real and $2$-adic settings, the characteristic is positive, and a naive transfer of Roth's exponent two fails. Frobenius powers can create unusually accurate rational approximations to algebraic formal power series. This is consistent with the degree-dependent bounds of Theorem~\ref{thm:linear}; it also explains why the three settings cannot be treated by one uniform version of Roth's theorem.

\subsection{Comparison of the three settings}
\begin{table}[htbp]
\centering\small
\begin{tabular}{@{}p{0.19\linewidth}p{0.20\linewidth}p{0.24\linewidth}p{0.26\linewidth}@{}}
\toprule
Setting & Approximation & Effective algebraic bound & Asymptotic perspective\\
\midrule
$\F_2((x))$ & $g/f$; polynomial-degree height & $L(\cS,N)\geq N/d-O(1)$ under the hypotheses of Theorem~\ref{thm:linear} & Frobenius obstructs a general Roth-type exponent two\\
$\Q_2$ & $a/q$; $\max\{|a|,q\}$ & $\lambda(\cS,N)\geq N/d-O(1)$ & $p$-adic Roth: $\lambda(\cS,N)\geq N/2-o(N)$\\
$\R$ & $a/q$; denominator $q$ & $\rho(\cS,N)\geq N/d-O(1)$ & Roth and continued fractions: $\rho(\cS,N)=N/2+o(N)$\\
\bottomrule
\end{tabular}
\caption{Rational approximation and algebraicity in the three settings. The displayed degree $d$ is the relevant algebraic degree; implicit constants depend on the algebraic element.}
\label{tab:comparison}
\end{table}
The central conclusion is not that the three complexities are equal, but that each is constrained by algebraicity in its \emph{own} completion. Understanding their behavior in the other two settings remains an important source of open problems.

\section{Numerical illustrations in the three settings}\label{sec:numerical}
We illustrate the three rational-approximation measures on six sequences for $1\leq N\leq250$. Linear complexity is calculated by Berlekamp--Massey. For $2$-adic complexity, writing $v=\sum_{j<N}s_j2^j$ and $m=2^N$, we test whether an odd $q\leq H$ exists with $qv\bmod m$ in $[0,H]\cup[m-H,m-1]$. The number of such denominators can be calculated using sums of integer floors evaluated by Euclidean recursion, and binary search yields the exact minimum height $H$. For rational complexity, the first $400$ digits enclose $\xi_{\cS}$ in a dyadic interval $[a,b]$. With $\delta=2^{-N}$, the least denominators of fractions in $[a-\delta,b+\delta]$ and $[b-\delta,a+\delta]$ give lower and upper bounds, respectively, for the minimum denominator defining rational complexity. We compute both by continued fractions. They agree in every case considered, certifying all the rational complexity values. The source package contains the exact integer heights and denominators, the data and the reproducible computation script.

The dashed line $N/2$ is included as a reference only. A finite plot does not prove an asymptotic statement. In particular, algebraicity of the original sequence does not in general establish algebraicity of its square-indexed subsequence.

\subsection{Automatic sequences}
Let $\mathcal T=(t_n)$ denote the Thue--Morse sequence and $\mathcal T^{(2)}=(t_{n^2})$ its square-indexed subsequence. The linear complexity of $\mathcal T$ is known exactly by \eqref{eq:tmlinear}, and the lower bound $\lambda(\mathcal T,N)\geq N/5$ follows from \cite{CCOW}; the conjecture $\lambda(\mathcal T,N)=N/2+O(\log N)$ is stated in Problem~\ref{prob:tmadic}. No corresponding asymptotic for $\rho(\mathcal T,N)$ is established here. For $\mathcal T^{(2)}$, the proved lower bound $L(\mathcal T^{(2)},N)\gg\sqrt N$ is much weaker than the numerical suggestion $L(\mathcal T^{(2)},N)=N/2+o(N)$. Its $2$-adic and rational complexities are largely unexplored.
\begin{figure}[htbp]\centering
\includegraphics[width=\linewidth]{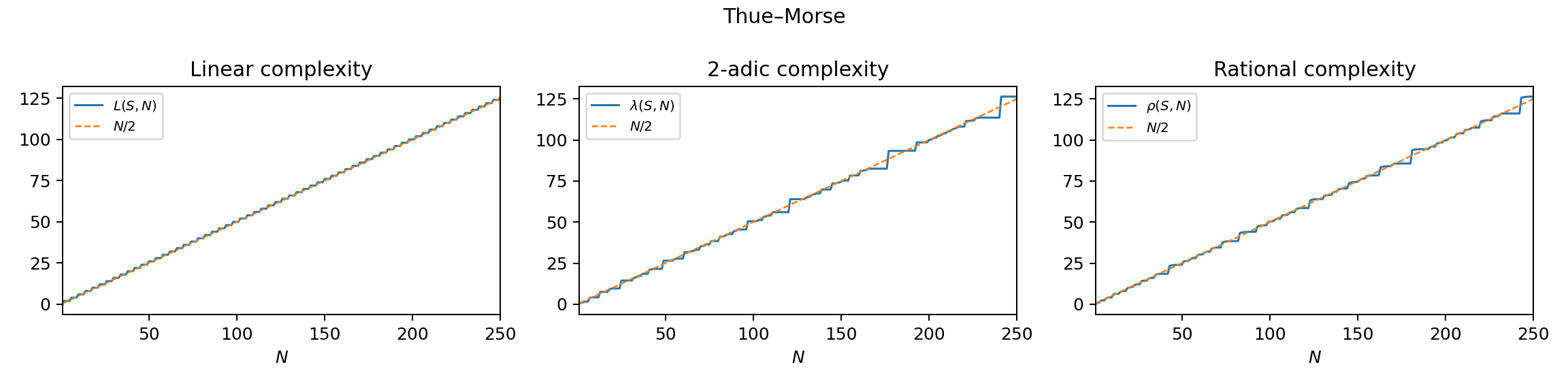}
\caption{Thue--Morse sequence: All three complexity profiles for $N\leq250$.}\label{fig:six-tm}
\end{figure}
\begin{figure}[htbp]\centering
\includegraphics[width=\linewidth]{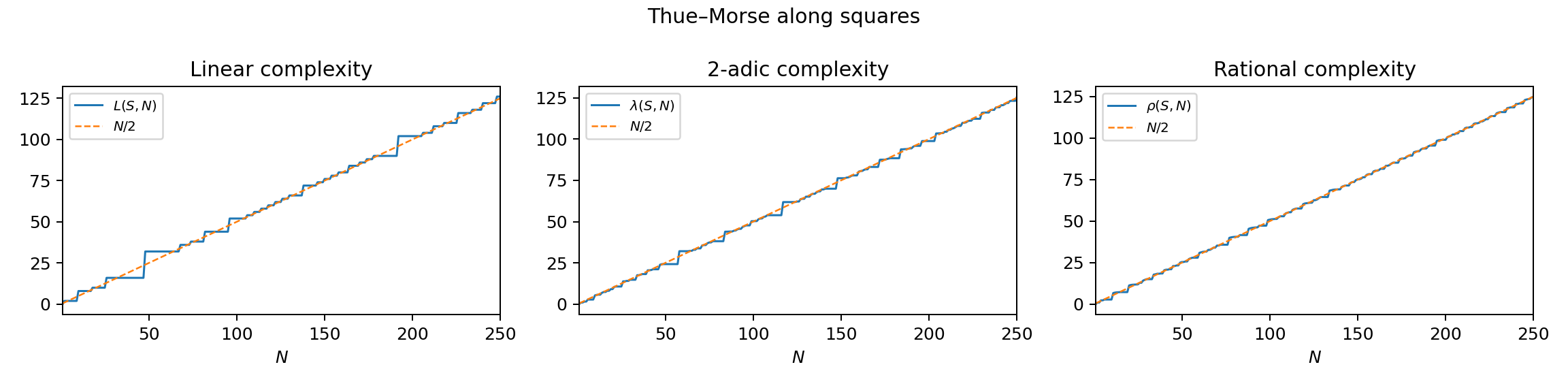}
\caption{Thue--Morse along squares: the numerical linear-complexity profile is close to $N/2$, but this is not proved. All three profiles are computed exactly.}\label{fig:six-tmsq}
\end{figure}

\subsection{$2$-adic algebraic sequences}
\begin{figure}[htbp]\centering
\includegraphics[width=\linewidth]{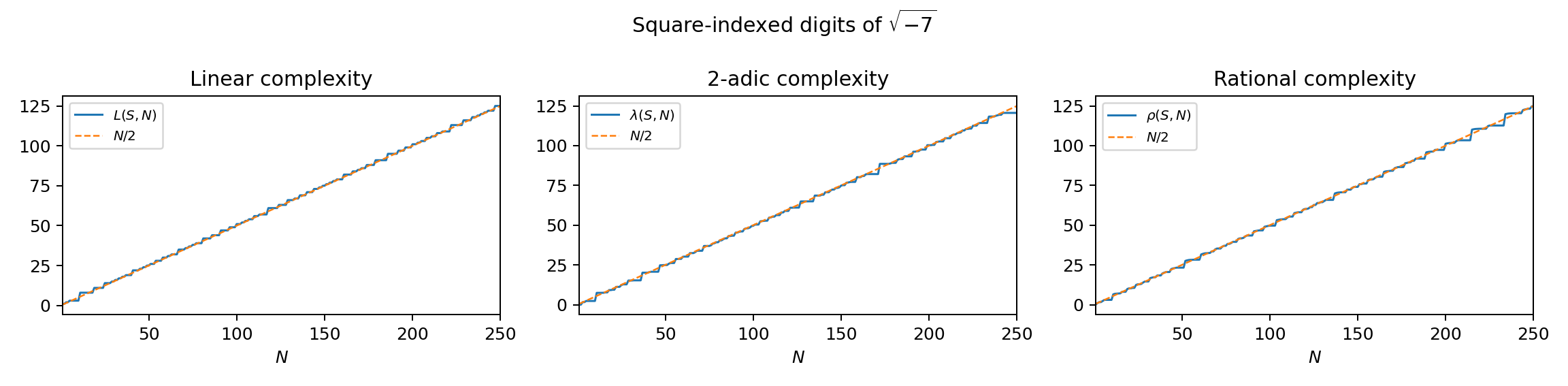}
\caption{Square-indexed digits of the selected $2$-adic root: all three asymptotic half-laws are open.}\label{fig:six-7sq}
\end{figure}

Choose a $2$-adic root $\alpha$ of $Y^2+7$ with the digit branch used in \eqref{eq:sqrt} and put $\alpha=\sum_{n\geq0}s_n2^n$. The algebraic lower bound gives $\lambda(\mathcal S,N)\geq(N-3)/2$; the general upper bound for quadratic algebraic $2$-adic integers then yields $\lambda(\mathcal S,N)=N/2+O(1)$. By contrast, $L(\mathcal S,N)=N/2+o(N)$ is a problem, not a theorem, and the real rational complexity is not controlled by the $2$-adic algebraicity. For the square-indexed digits $u_n=s_{n^2}$, none of these three asymptotics follows from the algebraicity of $\alpha$. The near-half linear complexity in Figure~\ref{fig:six-7sq} is experimental evidence only.
\begin{figure}[htbp]\centering
\includegraphics[width=\linewidth]{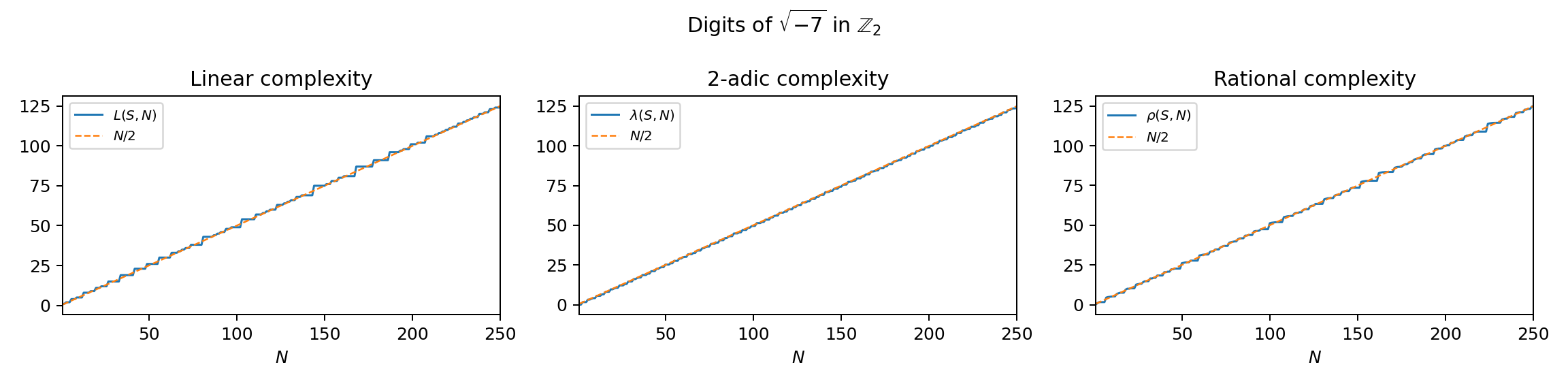}
\caption{Binary digits of the selected $2$-adic root of $Y^2+7$: the $2$-adic half-law is proved, while the linear half-law is conjectural.}\label{fig:six-7}
\end{figure}

\subsection{Real algebraic sequences}
Let $\mathcal R=(r_n)$ be the binary digits of $\xi=1/\sqrt{2}=\sum_{n\geq0}r_n2^{-n-1}$. Since $\xi$ is a quadratic irrational, its continued fraction is eventually periodic and has bounded partial quotients. Hence the denominator-based rational complexity satisfies $\rho(\mathcal R,N)=N/2+O(1)$ (indeed, this is stronger than Theorem~\ref{thm:realhalf}). Neither $L(\mathcal R,N)=N/2+o(N)$ nor a corresponding half-law for $\lambda(\mathcal R,N)$ is established by this argument. The square-indexed sequence $\mathcal R^{(2)}=(r_{n^2})$ is no longer known to represent an algebraic real number, and all three proposed half-laws are open.
\begin{figure}[htbp]\centering
\includegraphics[width=\linewidth]{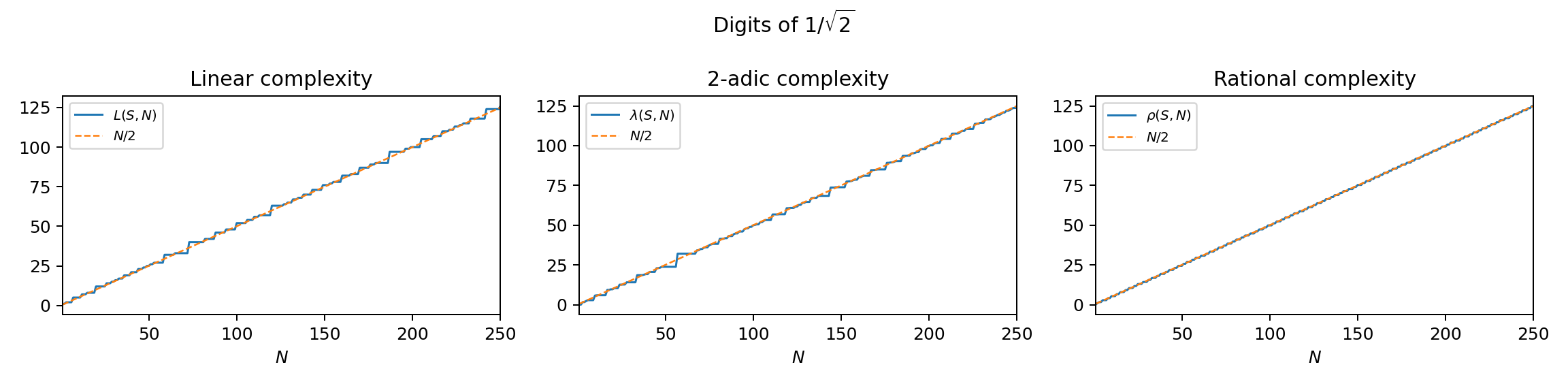}
\caption{Binary expansion of $1/\sqrt{2}$: rational complexity has a proved $N/2+O(1)$ asymptotic; the other two measures are investigated numerically.}\label{fig:six-real}
\end{figure}
\begin{figure}[htbp]\centering
\includegraphics[width=\linewidth]{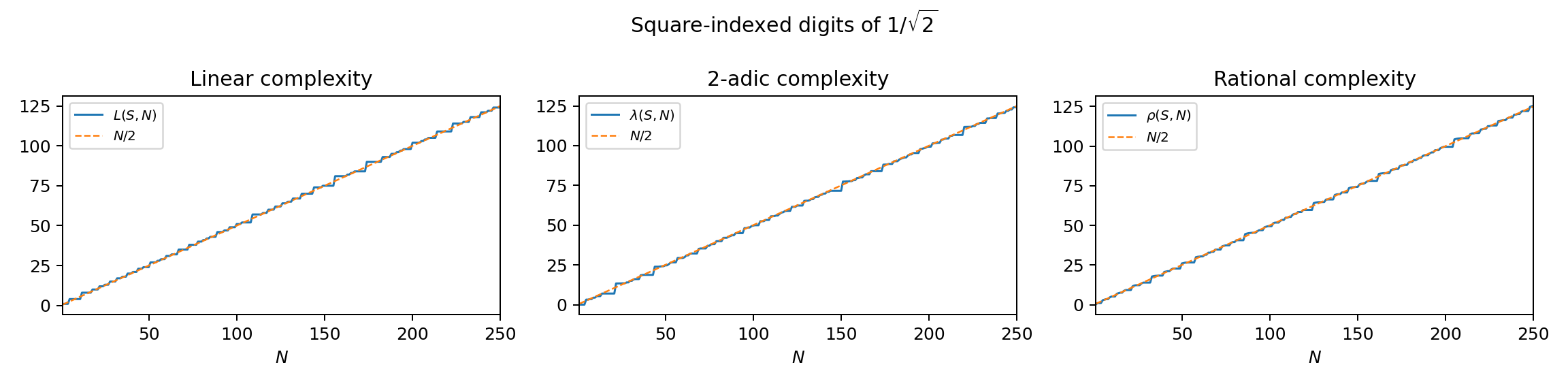}
\caption{Square-indexed binary digits of $1/\sqrt{2}$: the three asymptotic half-laws remain open.}\label{fig:six-realsq}
\end{figure}

\subsection{What is known and what remains open}
\begin{table}[htbp]\centering\footnotesize
\begin{tabular}{@{}p{.33\linewidth}p{.21\linewidth}p{.21\linewidth}p{.18\linewidth}@{}}\toprule
Sequence & Linear $L$ & $2$-adic $\lambda$ & Rational $\rho$\\\midrule
Thue--Morse & $N/2+O(1)$ proved & $\geq N/5$ proved; half-law conjectured & half-law open\\
Thue--Morse along squares & $\gg\sqrt N$ proved; half-law open & half-law open & half-law open\\
$2$-adic $\sqrt{-7}$ & half-law open & $N/2+O(1)$ proved & half-law open\\
$2$-adic $\sqrt{-7}$ along squares & half-law open & half-law open & half-law open\\
Real $1/\sqrt{2}$ & half-law open & half-law open & $N/2+O(1)$ proved\\
Real $1/\sqrt{2}$ along squares & half-law open & half-law open & half-law open\\\bottomrule
\end{tabular}
\caption{Proved bounds and suggested asymptotics. ``Half-law'' refers to $C(N)=N/2+o(N)$; it is not implied by the numerical plots.}\label{tab:six-summary}
\end{table}
\section{Algebraicity and subword complexity}\label{sec:intersections}
\subsection{Rationality and periodicity}
A binary sequence is ultimately periodic if and only if any one of the following holds: $G_{\cS}(x)$ is rational over $\F_2(x)$, $\alpha_{\cS}$ is rational over $\Q$, or $\xi_{\cS}$ is rational over $\Q$. For the real expansion, one must allow the familiar ambiguity of terminating and eventually-one binary expansions; both are ultimately periodic. These equivalences identify the algebraic degree-one case in each of the three settings.

For non-ultimately-periodic sequences the picture changes dramatically. Automatic sequences have only linearly many distinct factors of length $k$. In contrast, the binary digits of irrational algebraic numbers in either the real or the $2$-adic setting must have substantially larger factor complexity.
\begin{theorem}[Adamczewski--Bugeaud and related $p$-adic results \cite{ABcomplexity,CWalgebraic}]
If $\cS$ is the binary expansion of an irrational algebraic real number, or of an algebraic $2$-adic integer of degree at least two, then
\begin{equation}\label{eq:superlinear}
 \lim_{k\to\infty}\frac{p(\cS,k)}k=\infty.
\end{equation}
\end{theorem}
Thus the factor complexity of such a sequence is superlinear, although \eqref{eq:superlinear} does not imply normality or even the occurrence of all binary words.

\begin{corollary}
The only sequences that are both $2$-automatic and real algebraic are ultimately periodic. The same assertion holds for sequences that are both $2$-automatic and $2$-adic algebraic.
\end{corollary}
\begin{proof}
A non-ultimately-periodic automatic sequence satisfies $p(\cS,k)=O(k)$, which contradicts \eqref{eq:superlinear} if its real or $2$-adic value is irrational algebraic. The rational case is ultimately periodic.
\end{proof}
The separation between automatic and arithmetic algebraicity is therefore complete except for periodic sequences. In particular, the Thue--Morse sequence is neither real algebraic nor $2$-adic algebraic in the sense of \eqref{eq:three}, even though its formal generating series is quadratic.

\subsection{Real versus $2$-adic algebraicity}
The relationship between real algebraic and $2$-adic algebraic binary sequences is much less clear. The two conditions refer to different numbers constructed from the same digits, and neither of the preceding separation results compares them directly.
\begin{problem}\label{prob:intersection}
Determine the intersection of the classes of real algebraic and $2$-adic algebraic binary sequences. In particular, can a non-ultimately-periodic binary sequence belong to both classes?
\end{problem}
This question may be viewed as a simultaneous algebraicity problem in two different completions of $\Q$. The superlinear factor-complexity condition is necessary in both cases, but it does not resolve their intersection.

\section{Further problems and concluding remarks}
The three notions of algebraicity yield a useful taxonomy of binary sequences. For automatic sequences, linear complexity is well understood at the level of order of magnitude and sometimes exactly, while their bounded expansion complexity and linear subword complexity reveal strong nonrandom structure. Sparse subsequences such as $(t_{n^2})$ can destroy this structure and even become normal, but their precise linear complexity remains open.

For $2$-adic algebraic sequences, the $N$th $2$-adic complexity admits effective linear bounds. Whether their $N$th linear complexity typically follows the random benchmark is not known, even in the quadratic case. Conversely, the $2$-adic complexity of an automatic sequence such as Thue--Morse may be large despite the transcendence of its associated $2$-adic integer. For real algebraic sequences, Roth's theorem and continued fractions give the sharper asymptotic formula $\rho(\cS,N)=N/2+o(N)$, but comparatively little is known about their linear or $2$-adic complexity.

Several directions seem promising. One may study correlation measures and maximum-order complexity of the binary expansions of algebraic real or $2$-adic numbers, search for analogues of expansion complexity adapted to arithmetic algebraicity, and investigate the relation between normality and finite-prefix complexity. In addition, the simultaneous real/$2$-adic algebraicity problem (Problem~\ref{prob:intersection}) appears to be a basic structural question. The numerical profiles for our six explicit sequences resemble the typical half-law of random binary sequences over the investigated ranges. This does not indicate any implication between the three complexity measures: such behaviour is expected for almost all binary sequences. The challenge is rather to prove comparable estimates for explicitly described sequences. Algebraicity often supplies such a proof in its own setting, while estimates in the other two settings remain difficult or unknown. Thus several complementary measures remain indispensable.

\end{document}